\documentclass[10pt]{amsart}

\usepackage{mathtools,amsmath,amsthm,amsfonts,latexsym,amssymb,mathrsfs,setspace,verbatim,cite,tikz-cd,appendix,comment,enumitem,url}
\usepackage{fullpage}

\mathtoolsset{showonlyrefs=true}

\newtheorem{thm}{Theorem}

\newtheorem{lem}[thm]{Lemma}
\newtheorem{prop}[thm]{Proposition}

\numberwithin{thm}{section}
\numberwithin{equation}{section}

\theoremstyle{definition}

\newtheorem{question}[thm]{Question}

\newcommand{\rat}{\mathbb Q}
\newcommand{\real}{\mathbb R}

\newcommand{\alg}{\overline\rat}
\newcommand{\algt}{\alg^{\times}}

\newcommand{\nat}{\mathbb N}

\newcommand{\tors}{\mathrm{tors}}
\newcommand{\gal}{\mathrm{Gal}}

\newcommand{\supp}{\mathrm{supp}}

\newcommand{\noopsort}[1]{}

\begin{document}

\title[A Haar-like uniqueness property]{A Haar-like uniqueness property for measures on the places of $\overline{\mathbb Q}$}

\author[C.L. Samuels]{Charles L. Samuels}
\address{Christopher Newport University, Department of Mathematics, 1 Avenue of the Arts, Newport News, VA 23606, USA}
\email{charles.samuels@cnu.edu}
\thanks{This work was funded in part by the AMS-Simons Research Enhancement Grant for PUI Faculty.}

\begin{abstract}
	Using a certain invariant measure $\lambda$ on the set of places $Y$ of $\overline{\mathbb Q}$, Allcock and Vaaler showed how to represent 
	$\overline{\mathbb Q}^\times/{\overline{\mathbb Q}^\times_{\mathrm{tors}}}$ as an $L^1$-space.  Later work of the author established, among other things, the existence of many measures on $Y$
	which are used in various Riesz-type Representation Theorems.
	We define a natural Galois action on measures on $Y$ and prove that, up to local scaling, $\lambda$ is the unique measure which is invariant under this action.  In this way, $\lambda$ satisfies a uniqueness property 
	which is analogous to that of the Haar measure on a locally compact group.  Our work includes a complete classification of those measures which are invariant under open subgroups of
	$\mathrm{Gal}(\overline{\mathbb Q}/\mathbb Q)$.
\end{abstract}

\maketitle

\section{Introduction}

\subsection{Background} Let $K$ be a number field and write $M_K$ to denote the set of all places of $K$.   If $L/K$ is a finite extension and $w\in M_L$, then $w$ divides a unique place $v$ of $K$, and in this case, 
we write $K_w$ to denote the completion of $K$ with respect to $v$.   Fixing an algebraic closure $\alg$ of $\rat$, we let $Y$ be the set of all places of $\alg$ and define $Y(K,v) = \{y\in Y:y\mid v\}$.  Further setting
\begin{equation} \label{Jdef}
	\mathcal J = \left\{(K,v):[K:\rat]<\infty,\ v\in M_K\right\},
\end{equation}
Allcock and Vaaler \cite{AllcockVaaler} observed that $\{Y(K,v): (K,v)\in \mathcal J\}$ is a basis for a totally disconnected, Hausdorff topology on $Y$.  In this topology, $Y(K,v)$ is compact for all finite extensions $K/\rat$ and all $v\in M_K$.

Suppose that $G := \gal(\alg/\rat)$ is equipped with the usual profinite topology as in \cite[Ch. 7]{Milne} and let $\sigma\in G$.  Given a place $y\in Y$ and an absolute value $|\cdot |_y$ from $y$, we may define an 
absolute value $|\cdot|_{\sigma y}$ on $\alg$ according to the formula
\begin{equation} \label{AlgAction}
	|\alpha|_{\sigma y} = |\sigma^{-1}(\alpha)|_y\quad \mbox{for all }\alpha\in \alg.
\end{equation}
By applying the observations in \cite[\S 3]{AllcockVaaler}, this formula defines a unique place $\sigma y\in Y$ which is independent of the choice of absolute value $|\cdot|_y$. 
In this way, we obtain a left action of $G$ on $Y$ which, according to \cite[Lemma 3]{AllcockVaaler}, is continuous.  
Additionally, $\gal(\alg/K)$ acts transitively on $Y(K,v)$ for all $(K,v)\in \mathcal J$ (see \cite[Prop. 9.1]{Neukirch}).

Since $G$ is a compact group, it admits a finite, positive Borel measure $\nu$ satisfying the invariance property
\begin{equation} \label{HaarInvariance}
	\nu(\sigma(S)) = \nu(S)
\end{equation} 
for all Borel subsets $S \subseteq G$ and all $\sigma \in G$. Moreover, $\nu$ is unique up to a positive scalar multiple. Such a measure is called a \textit{Haar measure} on $G$ 
(see \cite{Cohn} or \cite{DeitmarEchterhoff} for a more detailed discussion). In the subsequent discussion, we shall assume that $\nu$ is normalized so that $\nu(G) = 1$.

As part of an effort to study the $\rat$-vector space $\mathcal G = \algt/\algt_\tors$, Allcock and Vaaler \cite[\S 4]{AllcockVaaler} utilized $\nu$ to 
construct a corresponding measure $\lambda$ on the Borel sets $\mathcal B$ of $Y$.    If $z_p\in Y(\rat,p)$ and $f:Y(\rat,p)\to \real$ is a continuous 
function, then we may define
\begin{equation} \label{LocalLambda}
	I_p(f) = \int_G f(\tau(z_p))d\nu(\tau).
\end{equation}
Since $G$ acts transitively on $Y(\rat,p)$ and because of the translation invariance property \eqref{HaarInvariance}, $I_p(f)$ is indeed independent of the particular place $z_p\in Y(\rat,p)$.
Now according to \cite[Theorem 4]{AllcockVaaler}, there exists a unique Borel measure $\lambda$ such that
\begin{equation} \label{LambdaDefinition}
	\sum_{p\in M_\rat} I_p(f) = \int_Y f(y)d\lambda(y)
\end{equation}
for all continuous functions $f:Y\to \real$ having compact support.  By making an appropriate choice for $f$, it is straightforward to verify that
\begin{equation} \label{LambdaMeasure}
	\lambda(Y(K,v)) = \frac{[K_v:\rat_v]}{[K:\rat]}\quad\mbox{for all } (K,v)\in \mathcal J,
\end{equation}
so in particular, $\lambda$ is a positive measure which is finite on open compact subsets of $Y$.  Moreover, the invariance of the Haar measure yields the corresponding invariance property
\begin{equation} \label{LambdaInvariance}
	\lambda(\sigma(A)) = \lambda(A)
\end{equation}
for all Borel subsets $A\subseteq Y$ and all $\sigma\in G$.  When $\mathcal G$ is equipped with a certain norm arising from the Weil height, 
Allcock and Vaaler \cite{AllcockVaaler} identified an isometric isomorphism between $\mathcal G$ and a dense $\rat$-linear subspace of
\begin{equation*}
	\left\{f\in L^1(Y,\mathcal B,\lambda): \int_Y f(y)d\lambda(y) = 0\right\}.
\end{equation*}
The results of \cite{AllcockVaaler} are closely connected to the earlier work of Gubler \cite{Gubler}, which reinterprets height functions as integrals. 
Chen and Moriwaki \cite{ChenMoriwaki} later extended Gubler's framework by working in the setting of adelic curves.

Because the construction of $\lambda$ relies on the invariance of the Haar measure, the methods of \cite[\S 4]{AllcockVaaler} do not provide instructions for building other measures on $Y$ or $Y(\rat,p)$. 
Nevertheless, many such measures exist and play an important role in various Riesz-type Representation Theorems for function
spaces on $\mathcal G$ (see \cite{SamuelsClassification,SamuelsConsistent,SamuelsRep,SamuelsMeasures}, for example). 
We pose the following local and global questions of whether $\lambda$ is unique in the same manner as the Haar measure.

\begin{question} \label{HaarQuestion}
	Suppose $\mu$ is a positive Borel measure on $Y$ which is finite on open compact subsets of $Y$.  Further assume that $\mu(\sigma(A)) = \mu(A)$ for all $A\in \mathcal B$ and all $\sigma\in G$.
	\begin{enumerate}[label=(\Alph*)]
		\item\label{LocalQuestion} For each place $p$ of $\rat$, does there exist $r_p\in \real$ such that  $\mu(A) = r_p\lambda(A)$ for all $A\in \mathcal B$ with $A\subseteq Y(\rat,p)$?
		\item\label{GlobalQuestion} Does there exist $r\in \real$ such that  $\mu(A) = r\lambda(A)$ for all $A\in \mathcal B$?
	\end{enumerate}
\end{question}

The goal of this article is to provide a complete solution to both parts of Question \ref{HaarQuestion}.  Specifically, our main results give an affirmative answer to \ref{LocalQuestion} and a 
negative answer to \ref{GlobalQuestion}.  In fact, we obtain a more general classification of those measures on $Y$ which are invariant under the open subgroups of $G$, i.e., 
the subgroups of the form $\gal(\alg/F)$ for number fields $F$.

The remainder of this article is organized in the following way.  We present our main results resolving Question \ref{HaarQuestion} in the next subsection.  
These results deal with measures on the ring of open compact subsets of $Y$, but are connected to Question \ref{HaarQuestion} via the Monotone Class Theorem and Carath\'eodory's Extension Theorem 
\cite[Theorems 1.1 \& 2.5]{Kallenberg}.  We present the proofs of our main results entirely within Section \ref{MainProofs}.
Finally, we use Section \ref{Consistent} to establish the link between our work and a related object found in \cite{SamuelsClassification,SamuelsConsistent,SamuelsRep,SamuelsMeasures}
called a consistent map.

\subsection{Main Results} \label{Mains}

Let $\mathcal R$ be the collection of all open compact subsets of $Y$.  It is straightforward to verify that $\mathcal R$ is a ring of sets under the definition provided by \cite[Ch. 1]{Kesavan}, 
i.e., it is closed under finite unions and set differences.  We caution the reader that $\mathcal R$ does not contain $Y$ and is not closed under countable unions, and hence, it is neither an algebra 
nor a $\sigma$-ring.  Regardless, $\mathcal R$ satisfies the following properties that are relevant to our goals:
\begin{enumerate}[label=(R\arabic*)]
	\item\label{LambdaDefine} Every element of $\mathcal R$ is a Borel set in $Y$, so in particular, $\lambda(A)$ is well-defined for all $A\in \mathcal R$.
	\item\label{Translation} If $\sigma\in G$ and $A\in \mathcal R$ then $\sigma(A)\in \mathcal R$.
	\item\label{UnionBreakdown} If $A$ is a non-empty element of $\mathcal R$ then there exists a number field $K$ and a finite set $T$ of places of $K$ such that
		\begin{equation*}
			A = \bigcup_{v\in T} Y(K,v).
		\end{equation*}
\end{enumerate}
We obtain \ref{LambdaDefine} since all open sets are Borel sets.  Additionally, \ref{Translation} holds because $G$ acts continuously on $Y$, and finally, \ref{UnionBreakdown} follows
from \cite[Lemma 1.1]{FiliMinerDirichlet}.  

Let $\mathcal R^*$ denote the collection of all finite signed measures on $\mathcal R$.  Whenever we discuss measures on $\mathcal R$ throughout this article, we shall understand it to refer to elements of
$\mathcal R^*$, i.e., measures which are finite and signed.  These assumptions cause $\mathcal R^*$ to be a vector space over $\real$ with addition and scalar multiplication defined by
\begin{equation*}
	(\mu_1 + \mu_2)(A) = \mu_1(A) + \mu_2(A)\quad\text{and}\quad (r\mu)(A) = r\mu(A).
\end{equation*}

Since all elements $A\in \mathcal R$ are compact, $A$ cannot be expressed as a countable disjoint union
unless that union also happens to be finite.  Therefore, countable additivity on $\mathcal R$ is equivalent to finite additivity.  If $\mu\in\mathcal R^*$ is positive, then 
both the Monotone Class Theorem and Carath\'eodory's Extension Theorem apply to yield a unique extension of $\mu$ to a Borel measure on $Y$ (see Theorems 1.1 and 2.5 of \cite{Kallenberg}, respectively).
However, since the Hahn Decomposition Theorem \cite[Theorem 9.1.1]{Kesavan} only applies to measures on a $\sigma$-algebra, we cannot apply this argument to all elements of $\mathcal R^*$.  
Aberg and the author \cite{AbergSamuels} provided a recipe to construct an element of $\mathcal R^*$ that does not extend to a signed Borel measure. 

We may now define a right action of $G$ on $\mathcal R^*$ via the formula
\begin{equation} \label{MuAction}
	(\mu\sigma)(A) = \mu(\sigma(A)).
\end{equation}
For each number field $F$, we say that $\mu$ is {\it $F$-Galois-Invariant} if $\mu\sigma = \mu$ for all $\sigma\in \gal(\alg/F)$.  Additionally, if $p$ is a place of $F$, we write 
$\mathcal R_p = \{A\in \mathcal R:A\subseteq Y(F,p)\}$.  Our first result is the following classification of all such elements of $\mathcal R^*$.

\begin{thm}\label{MainCorrespondence}
	Suppose that $\mu\in \mathcal R^*$ and $F$ is a number field.  Then $\mu$ is $F$-Galois-Invariant if and only if 
	\begin{equation}\label{MainCorrespondenceEq}
		\mu(A)  =  \frac{\mu(Y(F,p))}{\lambda(Y(F,p))} \lambda(A) 
	\end{equation}
	for all places $p$ of $F$ and all $A\in \mathcal R_p$. 
\end{thm}

Theorem \ref{MainCorrespondence} provides the affirmative answer to Question \ref{HaarQuestion}\ref{LocalQuestion} that we seek.  Indeed, if $\mu$ is a positive Borel measure on $Y$ which is finite on elements of $\mathcal R$ and 
$\mu(\sigma(A)) = \mu(A)$ for all $A\in \mathcal B$, then Theorem \ref{MainCorrespondence} identifies a point $r_p\in \real$ such that $\mu(A) = r_p\lambda(A)$ for all $A\in \mathcal R_p$.
Now, $\mathcal R_p$ serves as a $\pi$-system and $\{A\subseteq Y(\rat,p):\mu(A) = r_p\lambda(A)\}$ serves as a $\lambda$-system in the Monotone Class Theorem \cite[Theorem 1.1]{Kallenberg}, establishing
that $\mu(A) = r_p\lambda(A)$ for all Borel subsets $A\subseteq Y(F,p)$.

The referee pointed out an important connection between the assumptions of Question~\ref{HaarQuestion} and $\sigma$-finiteness.
Recall that a positive Borel measure $\mu$ on $Y$ is \textit{$\sigma$-finite} if $Y$ can be covered by a countable family $\{B_i\}_{i=1}^\infty$ of Borel sets satisfying $\mu(B_i) < \infty$ (see, e.g., \cite[Definition~1.2.2]{Kesavan}).  
If $\mu$ is finite on the elements of $\mathcal{R}$, it is immediately $\sigma$-finite, since $\{Y(\rat,p)\}$ covers $Y$ by open compact sets.
In general, however, the converse fails: one can construct a $\sigma$-finite positive Borel measure on $Y$ that is not finite on $\mathcal{R}$.
However, once the Galois invariance condition of Question~\ref{HaarQuestion} is imposed, the two conditions become equivalent.  	
Consequently, our affirmative answer to Question~\ref{HaarQuestion}\ref{LocalQuestion} applies to all $\sigma$-finite measures, rather than only those finite on $\mathcal{R}$.
	
Additionally, we point out a connection between Theorem~\ref{MainCorrespondence} and the theory of homogeneous spaces under a group action. Indeed, one can obtain an alternate proof of Theorem~\ref{MainCorrespondence} 
by invoking \cite[Theorem~1.5.3]{DeitmarEchterhoff}, for example. While our proof is more direct and develops the framework needed for our later results, this alternative approach is worth recording.

We shall now write $\mathcal S_F^*$ to denote the set of $F$-Galois-Invariant measures on $\mathcal R$ and define
\begin{equation*}
	\real^F = \left\{ (r_p)_{p\in M_F}: r_p\in \real\right\}.
\end{equation*}
Clearly $\mathcal S_F^*$ is a subspace of $\mathcal R^*$ containing $\lambda$, and $\real^F$ is an $\real$-vector space with the usual coordinate-wise addition and scalar multiplication.
By applying Theorem \ref{MainCorrespondence}, we establish that these two spaces are isomorphic.

\begin{thm} \label{GaloisIsomorphism}
	The map $\mu\mapsto (\mu(Y(F,p)))_{p\in M_F}$ is an $\real$-vector space isomorphism from $\mathcal S_F^*$ to $\real^F$.
\end{thm}

Equipped with Theorems \ref{MainCorrespondence} and \ref{GaloisIsomorphism}, we obtain our aforementioned negative answer to Question\ref{HaarQuestion}\ref{GlobalQuestion}.  Indeed, let 
$x = (x_p)_{p\in M_F}$ be an element of $\real^F$ and let $\mu$ be the corresponding $F$-Galois-Invariant measure on $\mathcal R$ from Theorem \ref{GaloisIsomorphism}.  If $x$ has positive entries, 
then Theorem \ref{MainCorrespondence} shows that $\mu$ must be a positive measure on $\mathcal R$, so by our earlier observations, $\mu$ has a unique extension to a Borel measure on $Y$.
When applying Theorem \ref{GaloisIsomorphism} with $F = \rat$, the measure $\lambda$ corresponds to ${\bf 1} = (1,1,1,\ldots) \in \real^\rat$.  Certainly there are many elements of $\real^\rat$ having 
positive entries that are not scalar multiples of ${\bf 1}$, so as a result, we obtain many $\rat$-Galois-Invariant Borel measures that are not multiples of $\lambda$.

Up to this point, our results attempt to classify all $F$-Galois-Invariant measures on $\mathcal R$.  We close our introduction with a result showing that not all measures on $\mathcal R$ fall
into the category described by Theorems \ref{MainCorrespondence} and \ref{GaloisIsomorphism}.  For an algebraic extension $E/\rat$, our definition of Galois Invariance
generalizes easily to this setting, i.e., $\mu\in \mathcal R^*$ is {\it $E$-Galois-Invariant} if $\mu\sigma = \mu$ for all $\sigma\in \gal(\alg/E)$.

A subset $X\subseteq Y$ is called {\it decomposable} if there exists a number field $F$ and a set of places $T$ of $F$ such that
\begin{equation*}
	X = \bigcup_{p\in T} Y(F,p).
\end{equation*}
In view of \ref{UnionBreakdown}, every element of $\mathcal R$ is decomposable, and in addition, if $A\in \mathcal R$ then $A\cap X\in \mathcal R$.
It is worth noting that this second condition would not hold under the weaker assumption that $X$ is open in $Y$ since then $A\cap X$ may not be compact.
We say that $\mu\in \mathcal R^*$ is {\it supported on $X$} if
\begin{equation*}
	A\in \mathcal R \text{ and } A\cap X = \emptyset \quad\implies\quad \mu(A) = 0.
\end{equation*}
In this case, we observe plainly that $\mu(A) = \mu(A\cap X)$ for all $A\in\mathcal R$, and we write $\supp(\mu)\subseteq X$.

\begin{thm} \label{InfiniteInvariant}
	If $E$ is an infinite algebraic extension of $\rat$ and $X$ is a cocompact decomposable subset of $Y$, then there exists a positive element $\mu\in \mathcal R^*$ such that
	\begin{enumerate}[label=(\roman*)]
		\item $\mu$ is $E$-Galois-Invariant
		\item $\mu$ is not $K$-Galois-Invariant for any number field $K\subseteq E$.
		\item $\supp(\mu) \subseteq X$.
	\end{enumerate}
\end{thm}

Applying Theorem \ref{InfiniteInvariant} with $E = \alg$ yields a positive measure on $\mathcal R$ which is not $K$-Galois-Invariant for any number field $K$.
As noted earlier, $\mu$ has a unique extension to a positive Borel measure on $Y$.

\section{Proofs of our Main Results} \label{MainProofs}

\subsection{Proof of Theorem \ref{MainCorrespondence}} \label{MainCorrProof}

Suppose that $F$ is a number field and $p$ is a place of $F$.  For each finite Galois extension $K/F$, we follow the notation of \cite{AllcockVaaler} and write $W_p(K/F)$ 
to denote the set of places of $K$ that divide $p$.  It is well-known that $\gal(K/F)$ acts transitively on $W_p(K/F)$ via the formula
\begin{equation*}
	|\alpha|_{\tau(v)} = |\tau^{-1}(\alpha)|_v.
\end{equation*}
We also recall that $\gal(\alg/F)$ acts transitively on $Y(F,p)$ via the analogous formula \eqref{AlgAction}.  We invite the reader to consult \cite[Ch. 9]{Neukirch} for a detailed discussion
of both actions.  For our purposes, we require the following lemma.

\begin{lem} \label{ActionRelation}
	Let $K/F$ be a finite Galois extension and let $v$ be a place of $K$.  Assume that $\sigma\in \gal(\alg/F)$ and $\bar\sigma$ is the restriction of $\sigma$ to $K$.  
	Then $\bar\sigma\in \gal(K/F)$ and $\sigma(Y(K,v)) = Y(K,\bar\sigma(v))$.
\end{lem}
\begin{proof}
	The claim that $\bar\sigma\in \gal(K/F)$ is obvious, so we proceed by assuming that $y\in \sigma(Y(K,v))$.  Therefore, there exists $x\in Y(K,v)$ such that $y = \sigma(x)$.
	Now let $|\cdot|_y$ be an absolute value from $y$ and $\alpha\in K$.  We apply \eqref{AlgAction} to obtain that
	\begin{equation*}
		|\alpha|_y = |\alpha|_{\sigma(x)} = |\sigma^{-1}(\alpha)|_x.
	\end{equation*}
	However, $x$ is assumed to divide $v$, and therefore, the restriction of $|\cdot|_x$ to $K$ is an absolute value $|\cdot |_v$ from $v$.  These observations yield
	\begin{equation*}
		|\alpha|_y = |\sigma^{-1}(\alpha)|_v.
	\end{equation*}
	The map $\sigma\mapsto\bar \sigma$ is a group homomorphism, so we now obtain
	\begin{equation*}
		|\alpha|_y = |\bar\sigma^{-1}(\alpha)|_v = |\alpha|_{\bar\sigma(v)}.
	\end{equation*}
	As this equality holds for all $\alpha\in K$, we have shown that $y\mid \bar\sigma(v)$, as required.
	
	We have now established that
	\begin{equation} \label{FirstContain}
		\sigma(Y(K,v)) \subseteq Y(K,\bar\sigma(v)) 
	\end{equation}
	for all $\sigma\in \gal(\alg/F)$ and all places $v$ of $K$.  To prove the reverse containment, we let $\tau = \sigma^{-1}$ and $w = \bar\sigma(v)$.  We now apply \eqref{FirstContain}
	with $\tau$ in place of $\sigma$ and $w$ in place of $v$ to obtain
	\begin{equation*}
		\tau(Y(K,w)) \subseteq Y(K,\bar\tau(w)).
	\end{equation*}
	These observations yield
	\begin{equation*}
		\sigma^{-1}(Y(K,\bar\sigma(v))) \subseteq Y(K,\bar\sigma^{-1}(w)) = Y(K,v),
	\end{equation*}
	and therefore $Y(K,\bar\sigma(v)) \subseteq\sigma(Y(K,v))$, as required.
\end{proof}

With the formula from Lemma \ref{ActionRelation}, we are ready to proceed with the proof of our first main theorem.

\begin{proof}[Proof of Theorem \ref{MainCorrespondence}]
	We first assume that $\mu$ is $F$-Galois-Invariant.  Let $p$ be a place of $F$ and let $A\in\mathcal R$ be such that $A\subseteq Y(F,p)$.  If $A=\emptyset$ then the result is trivial, so we assume
	$A\ne\emptyset$ and use \ref{UnionBreakdown} to obtain a number field $K$ and a finite set $T$ of places of $K$ such that
	\begin{equation*}
		A = \bigcup_{v\in T} Y(K,v).
	\end{equation*}
	We may assume without loss of generality that $K$ is a finite Galois extension of $F$, and since $A\subseteq Y(F,p)$, we have $v\mid p$ for all $v\in T$.  Now using the fact that $\mu$ is a measure,
	we obtain
	\begin{equation} \label{ASep}
		\mu(A) = \sum_{v\in T} \mu(Y(K,v)).
	\end{equation}
	
	We claim that all summands on the right hand side of \eqref{ASep} are equal.  To see this, let $v_1,v_2\in T$.   Since $v_1$ and $v_2$ both divide $p$ and $\gal(K/F)$ acts transitively on $W_p(K/F)$,
	there must exist $\bar\sigma\in \gal(K/F)$ such that $\bar\sigma(v_1) = v_2$.  Since the restriction map from $\gal(\alg/F)$ to $\gal(K/F)$ is surjective, we let $\sigma$ be a point in the
	preimage of $\bar\sigma$ under this map.  Now we apply Lemma \ref{ActionRelation} to get
	\begin{equation*}
		\sigma(Y(K,v_1)) = Y(K,\bar\sigma(v_1)) = Y(K,v_2).
	\end{equation*}
	Since $\mu$ was assumed to be $F$-Galois-Invariant, we find that
	\begin{equation*}
		\mu(Y(K,v_1)) = \mu(Y(K,v_2)).
	\end{equation*}
	As a result, we have established our claim that all summands on the right hand side of \eqref{ASep} are equal.
	
	Now fix a place $w\in T$, so applying \eqref{ASep}, we obtain
	\begin{equation} \label{MuSimplify}
		\mu(A) = \#T\cdot \mu(Y(K,w)).
	\end{equation}
	Since $\lambda$ is also $K$-Galois-Invariant, the same argument yields $\lambda(A) = \#T\cdot \lambda(Y(K,w))$, and when combined with \eqref{MuSimplify}, we are led to
	\begin{equation*}
		\mu(A) = \frac{\mu(Y(K,w))}{\lambda(Y(K,w))} \cdot \lambda(A).
	\end{equation*}
	By the same argument as above, we have
	\begin{equation*}
		\mu(Y(F,p)) = \#W_p(K/F)\cdot  \mu(Y(K,w))\quad\text{and}\quad \lambda(Y(F,p)) = \#W_p(K/F)\cdot  \lambda(Y(K,w)),
	\end{equation*}
	and it follows that
	\begin{equation*}
		\mu(A) = \frac{\mu(Y(F,p))}{\lambda(Y(F,p))} \cdot \lambda(A),
	\end{equation*}
	as required.
	
	Now suppose that $\mu$ satisfies
	\begin{equation} \label{MuLambdaStart}
		\mu(A) = \frac{\mu(Y(F,p))}{\lambda(Y(F,p))} \cdot \lambda(A)
	\end{equation}
	for all places $p$ of $F$ and all $A\in \mathcal R$ with $A\subseteq Y(F,p)$.  We assume that $B\in \mathcal R$ and $\sigma\in \gal(\alg/F)$, so we certainly have
	\begin{equation*}
		B = \bigcup_{p\in M_F} (B\cap Y(F,p))\quad \text{and}\quad \sigma(B) = \bigcup_{p\in M_F} \sigma(B\cap Y(F,p)).
	\end{equation*}
	For both formulas, the individual terms on the right hand side are open and compact, and therefore, we may apply the additivity of $\mu$ to obtain
	\begin{equation*}
		\mu(B) = \sum_{p\in M_F} \mu(B\cap Y(F,p))\quad\text{and}\quad \mu(\sigma(B)) =  \sum_{p\in M_F} \mu(\sigma(B\cap Y(F,p))).
	\end{equation*}
	Since $B\cap Y(F,p)\in \mathcal R$ and $B\cap Y(F,p) \subseteq Y(F,p)$, we apply \eqref{MuLambdaStart} with $B\cap Y(F,p)$ in place of $A$.  This yields
	\begin{equation*}
		\mu(B) = \sum_{p\in M_F} \mu(B\cap Y(F,p)) = \sum_{p\in M_F} \frac{\mu(Y(F,p))}{\lambda(Y(F,p))} \cdot \lambda(B\cap Y(F,p)),
	\end{equation*}
	and since $\lambda$ is known to be $F$-Galois-Invariant, we get
	\begin{equation*}
		\mu(B) = \sum_{p\in M_F} \frac{\mu(Y(F,p))}{\lambda(Y(F,p))} \cdot \lambda(\sigma(B\cap Y(F,p))).
	\end{equation*}
	Because of the continuity of the Galois action on $Y$, $\sigma(B\cap Y(F,p))$ is also an open compact subset of $Y(F,p)$.  Hence, we may again apply \eqref{MuLambdaStart},
	but this time with $A = \sigma(B\cap Y(F,p))$, to obtain
	\begin{equation*}
		\mu(B) =  \sum_{p\in M_F}\mu(\sigma(B\cap Y(F,p))) = \mu(\sigma(B)),
	\end{equation*}
	which completes the proof.
\end{proof}

\subsection{Proof of Theorem \ref{GaloisIsomorphism}}

If $A\in \mathcal R$, we recall that there exists a number field $K$ and a finite set $T$ of places of $K$ such that
\begin{equation*}
	A = \bigcup_{v\in T} Y(K,v).
\end{equation*}
Of course, the number field $K$ is not unique.  Indeed, once $K$ is selected, any finite extension of $K$ can also be used to construct the same formula.  However, given a particular choice of $K$,
our first observation shows that $T$ is unique.

\begin{lem} \label{UniqueT}
	Suppose $K$ is a number field.  If $S$ and $T$ are finite sets of places of $K$ such that
	\begin{equation*}
		\bigcup_{v\in T} Y(K,v) = \bigcup_{v\in S} Y(K,v)
	\end{equation*}
	then $S = T$.
\end{lem}
\begin{proof}
	Suppose that $v\in T$.  The set $Y(K,v)$ is non-empty, and if $x\in Y(K,v)$, then by our assumption, $x$ must divide a place in $S$.
	But of course, $v$ is the unique place of $K$ such that $x\mid v$, which means $v\in S$.  Now the reverse set containment is obtained in the same way.
\end{proof}

We now proceed with our proof of our second main result.

\begin{proof}[Proof of Theorem \ref{GaloisIsomorphism}]
	Let $f:\mathcal S_F^*\to \real^F$ denote the map given in the theorem and note that $f$ is clearly linear.  To see that $f$ is injective, we assume that $\mu\in \mathcal S_F^*$ is such that $f(\mu) = 0$.
	That is, $\mu(Y(F,p)) = 0$ for all $p\in M_F$.  Now let $A\in \mathcal R$ and note
	\begin{equation*}
		A = \bigcup_{p\in M_F} (A\cap Y(F,p)).
	\end{equation*}
	Now applying Theorem \ref{MainCorrespondence}, we obtain
	\begin{equation*}
		\mu(A) = \sum_{p\in M_F} \mu(A\cap Y(F,p)) = \sum_{p\in M_F} \frac{\mu(Y(F,p))}{\lambda(Y(F,p))} \cdot \lambda(A\cap Y(F,p)) = 0,
	\end{equation*}
	and it follows that $f$ is injective.
	
	To prove that $f$ is surjective, we assume that $x = (x_p)_{p\in M_F}$ and seek a measure $\mu\in \mathcal S_F^*$ such that
	\begin{equation*}
		\mu(Y(F,p)) = x_p\quad\text{for all } p\in M_F.
	\end{equation*}
	For each finite extension $K$ of $F$ and each place $v$ of $K$, we write $x_v = x_p$ and $Y(F,v) = Y(F,p)$ in the case where $v\mid p$.  For a set $A\in \mathcal R$ of the form
	\begin{equation} \label{ARep}
		A = \bigcup_{v\in T}Y(K,v),
	\end{equation}
	we define
	\begin{equation} \label{mkdef}
		\mu_K(A) = \sum_{v\in T} \frac{\lambda(Y(K,v))}{\lambda(Y(F,v))} \cdot x_v.
	\end{equation}
	Because of Lemma \ref{UniqueT}, the right hand side of \eqref{mkdef} is indeed independent of $T$.  
	
	We claim that $\mu_K(A)$ is also independent of $K$.  To see this, suppose that $K$ and $L$ are number fields and $T$ and $S$ are finite sets of places such that
	\begin{equation*}
		A = \bigcup_{v\in T}Y(K,v) = \bigcup_{w\in S}Y(L,w).
	\end{equation*}
	Let $E$ be a finite extension of both $K$ and $L$, so we may rewrite this formula as
	\begin{equation*}
		A = \bigcup_{v\in T}\bigcup_{u\mid v} Y(E,u) = \bigcup_{w\in S} \bigcup_{u\mid w} Y(E,u).
	\end{equation*}
	Let $T'$ and $S'$ be the set of all places of $E$ that divide a place in $T$ and $S$, respectively.  This notation leads to
	\begin{equation*}
		A = \bigcup_{u\in T'} Y(E,u) = \bigcup_{u\in S'} Y(E,u),
	\end{equation*}
	and according to Lemma \ref{UniqueT}, $S'=T'$.  Now applying the definition \eqref{mkdef}, we obtain
	\begin{align*}
		\mu_E(A) & = \sum_{u\in T'}  \frac{\lambda(Y(E,u))}{\lambda(Y(F,u))} \cdot x_u \\
				& = \sum_{v\in T} \sum_{u\mid v} \frac{\lambda(Y(E,u))}{\lambda(Y(F,u))} \cdot x_u
	\end{align*}
	Now if $u\mid v$ then $u$ and $v$ divide the same place $p$ of $F$, so $x_u = x_v$ and $Y(F,u) = Y(F,v)$ and
	\begin{align*}
		\mu_E(A) & = \sum_{v\in T} \frac{x_v}{\lambda(Y(F,v))} \sum_{u\mid v} \lambda(Y(E,u)) \\
			& = \sum_{v\in T} \frac{x_v}{\lambda(Y(F,v))} \lambda\left( \bigcup_{u\mid v} Y(E,u)\right) \\
			& = \sum_{v\in T} \frac{x_v}{\lambda(Y(F,v))} \lambda(Y(K,v)) \\
			& = \mu_K(A).
	\end{align*}
	By the same argument, we also have $\mu_E(A) = \mu_L(A)$, and we conclude that \eqref{mkdef} is independent of $K$.  We may now set
	\begin{equation*}
		\mu(A) = \begin{cases} 0 & \text{if } A= \emptyset \\ \mu_K(A) & \text{if } A\ne\emptyset.
				\end{cases}
	\end{equation*}
	To complete the proof, it remains to establish the following:
	\begin{enumerate}[label=(\roman*)]
		\item\label{Surjective} $f(\mu) = x$, or equivalently, $\mu(Y(F,p)) = x_p$ for all $p\in M_F$.
		\item\label{Measure} $\mu$ is a measure on $\mathcal R$.
		\item\label{Invariant} $\mu$ is $F$-Galois-Invariant
	\end{enumerate}
		
	By using $K = F$ and $T=\{p\}$ in \ref{ARep}, we immediately obtain $\mu(Y(F,p)) = x_p$ for all $p\in M_F$ establishing \ref{Surjective}.  
	
	For \ref{Measure}, since every set in $\mathcal R$ is open and compact, it is sufficient to prove that $\mu$ is finitely additive.  Hence, we assume that $A,B\in \mathcal R$
	are disjoint sets and seek to prove $\mu(A\cup B) = \mu(A) + \mu(B)$.  If either set is empty, then the equality is trivial, so we may assume that $A$ and $B$ have the form
	\begin{equation*}
		A = \bigcup_{v\in T} Y(K,v)\quad\text{and}\quad B = \bigcup_{v\in S} Y(K,v)
	\end{equation*}
	for some finite sets $S$ and $T$ of places of $K$.  Since $A$ and $B$ are disjoint, $S$ and $T$ must also be disjoint, and
	\begin{equation*}
		A \cup B = \bigcup_{v\in T\cup S} Y(K,v).
	\end{equation*}
	These observations yield
	\begin{align*}
		\mu(A\cup B) & = \sum_{v\in T\cup S} \frac{\lambda(Y(K,v))}{\lambda(Y(F,v))} \cdot x_v \\
					& = \sum_{v\in T} \frac{\lambda(Y(K,v))}{\lambda(Y(F,v))} \cdot x_v + \sum_{v\in S} \frac{\lambda(Y(K,v))}{\lambda(Y(F,v))} \cdot x_v \\
					& = \mu(A) + \mu(B).
	\end{align*}
	
	Finally, to prove \ref{Invariant}, we seek to apply Theorem \ref{MainCorrespondence}.  To this end, we assume $A\in \mathcal R$ is nonempty with $A\subseteq Y(F,p)$.
	We may also assume that $A$ has the form \eqref{ARep}, and therefore, our definition of $\mu(A)$ yields
	\begin{equation*}
		\mu(A) = \sum_{v\in T} \frac{\lambda(Y(K,v))}{\lambda(Y(F,v))} \cdot x_v.
	\end{equation*}
	Since we have assumed $A\subseteq Y(F,p)$, we must have $v\mid p$ for all $v\in T$.  In particular, we may now write
	\begin{align*}
		\mu(A) & = \frac{x_p}{\lambda(Y(F,p))} \sum_{v\in T} \lambda(Y(K,v)) \\
			& = \frac{\mu(Y(F,p))}{\lambda(Y(F,p))} \sum_{v\in T} \lambda(Y(K,v)) \\
			&  = \frac{\mu(Y(F,p))}{\lambda(Y(F,p))} \cdot \lambda\left( \bigcup_{v\in T} Y(K,v)\right) \\
			& =\frac{\mu(Y(F,p))}{\lambda(Y(F,p))} \cdot \lambda(A).
	\end{align*}
	Therefore, $\mu$ satisfies the conditions of Theorem \ref{MainCorrespondence} and we conclude that $\mu$ is $F$-Galois-Invariant.
\end{proof}

\subsection{Proof of Theorem \ref{InfiniteInvariant}}

 We start with the following lemma showing how to construct measures that satisfy certain invariance conditions.

\begin{lem} \label{ExtensionInvariance}
	Let $E$ and $F$ be number fields with $F\subsetneq E$.  Then there exist infinitely many places $p$ of $F$ for which there exists a positive measure $\mu = \mu_p\in \mathcal R^*$ satisfying
	\begin{enumerate}[label=(\roman*)]
		\item $\supp(\mu) \subseteq Y(F,p)$
		\item $\mu$ is $E$-Galois-Invariant
		\item $\mu$ is not $F$-Galois-Invariant
	\end{enumerate}
\end{lem}
\begin{proof}
	It follows from \cite[Ch I, Prop 8.3]{Neukirch} that there exist infinitely many places of $F$ that split into at least two places of $E$.  We shall assume that $p$ is one of these places.
	Now let $q_1,q_2,\ldots, q_n$, with $n\geq 2$, be the precise list of places of $E$ that divide $p$.  We define $y = (y_q)_{q\in M_E}$ so that $y_q = 0$ for all $q\nmid p$ and
	\begin{equation} \label{NonGaloisY}
		y_{q_i} = \frac{\lambda(Y(E,q_i))}{\lambda(Y(F,p))} + \begin{cases} 1/[E:F] & \text{if } i = 1 \\
														-1/[E:F] & \text{if } i = 2\\
														0 & \text{if } i \in \{3, 4,\ldots, n\}
											\end{cases}
	\end{equation}	
	We now apply Theorem \ref{GaloisIsomorphism} to obtain an $E$-Galois-Invariant element $\mu\in \mathcal R^*$ such that $\mu(Y(E,q)) = y_q$ for all $q\in M_E$.
	We note that
	\begin{equation*}
		y_{q_2} = \frac{[E_{q_2}:F_p]}{[E:F]} - \frac{1}{[E:F]} \geq 0
	\end{equation*}
	and $y_q$ is clearly non-negative for all other $q\in M_E$, we obtain from Theorem \ref{MainCorrespondence} that $\mu$ is positive.
	Since $\mu(Y(E,q)) = 0$ for all $q\nmid p$ and $\mu$ is $E$-Galois-Invariant, we may apply Theorem \ref{MainCorrespondence} again to conclude that $\supp(\mu)\subseteq Y(F,p)$.
	Finally, we note that 
	\begin{equation*}
		\mu(Y(F,p)) = \sum_{q\mid p} \mu(Y(E,q)) = \sum_{q\mid p} \frac{\lambda(Y(E,q))}{\lambda(Y(F,p))}  = 1.
	\end{equation*}
	If $\mu$ were $F$-Galois-Invariant, then Theorem \ref{MainCorrespondence} would imply that 
	\begin{equation*}
		y_{q_1} = \mu(Y(E,q_1)) = \frac{\mu(Y(F,p))}{\lambda(Y(F,p))} \cdot \lambda(Y(E,q_1)) = \frac{\lambda(Y(E,q_1))}{\lambda(Y(F,p))},
	\end{equation*}
	which contradicts \eqref{NonGaloisY}
		
\end{proof}

In the proof of Lemma \ref{ExtensionInvariance}, there is nothing special about the choice of $1/[E:F]$ and $-1/[E:F]$ in \eqref{NonGaloisY}.  In that step, it is necessary only to choose these values so that they are not all $0$, but their sum over 
all $q_i$ is equal to $0$.  As a result, one can construct many examples of measures that satisfy the conclusion of the lemma.
We now assemble the results of Lemma \ref{ExtensionInvariance} into an arbitrary tower of number fields.

\begin{lem} \label{NestedFields}
	Suppose that $F, F_1,F_2,F_3,\ldots$ are number fields such that
	\begin{equation*}
		F = F_1\subsetneq F_2\subsetneq F_3\subsetneq \cdots
	\end{equation*}
	and $X$ is a cocompact decomposable subset of $Y$.  Then there exists a set $\{p_n:n\in \nat\}$ of distinct places of $F$ and a set $\{\mu_n:n\in \nat\}$ of positive measures in $\mathcal R^*$ such that
	the following hold:
	\begin{enumerate}[label=(\roman*)]
		\item $\supp(\mu_n) \subseteq Y(F,p_n) \subseteq X$.
		\item $\mu_n$ is $F_{n+1}$-Galois-Invariant.
		\item $\mu_n$ is not $F_n$-Galois-Invariant.
	\end{enumerate}
\end{lem}
\begin{proof}
	Since $X$ is assumed to be cocompact, there exists a finite set $T$ of places of $F$ such that
	\begin{equation*}
		Y\setminus X \subseteq \bigcup_{p\in T} Y(F,p).
	\end{equation*}
	Then by taking the complement of both sides and letting $S = M_F \setminus T$, we obtain
	\begin{equation*}
		\bigcup_{p\in S} Y(F,p) \subseteq X.
	\end{equation*}
	We shall define the sequences $\{p_n\}$ and $\{\mu_n\}$, along with a supplementary sequence $\{q_n\}$ of places of $F_n$, recursively beginning with $n=1$.
	
	We apply Lemma \ref{ExtensionInvariance} to obtain a place $q_1\in S$ and a measure $\mu_1\in \mathcal R^*$ such that
	$\supp(\mu_1) \subseteq Y(F,q_1)$ and $\mu_1$ is $F_2$-Galois-Invariant but not $F_1$-Galois-Invariant.   Now set $p_1 = q_1$ so that the following hold:
	\begin{enumerate}[label=(\roman*)]
		\item $\supp(\mu_1) \subseteq Y(F,p_1) \subseteq X$.
		\item $\mu_1$ is $F_2$-Galois-Invariant.
		\item $\mu_1$ is not $F_1$-Galois-Invariant.
	\end{enumerate}
	In other words, we have selected $p_1$ and $\mu_1$ in a way that satisfies the conclusion of the lemma.
	
	Now assume that $p_k$ and $\mu_k$ are already assumed to satisfy the following for all $k<n$:
	\begin{enumerate}[label=(\roman*)]
		\item $\supp(\mu_k) \subseteq Y(F,p_k) \subseteq X$.
		\item $\mu_k$ is $F_{k+1}$-Galois-Invariant.
		\item $\mu_k$ is not $F_k$-Galois-Invariant.
	\end{enumerate}
	Of course, there are only finitely many places of $F_n$ which divide a place in $T$ or divide a place $p_k$ for some $k<n$.
	Therefore, according to Lemma \ref{ExtensionInvariance}, we may select place $q_n$ of $F_n$ which does not divide a place in $T \cup \{p_k:k\in \nat,\ k<n\}$
	and a measure $\mu_n$ such that
	\begin{enumerate}[label=(\roman*)]
		\item $\supp(\mu_k) \subseteq Y(F,q_n)$.
		\item $\mu_n$ is $F_{n+1}$-Galois-Invariant.
		\item $\mu_n$ is not $F_n$-Galois-Invariant.
	\end{enumerate}
	Certainly $q_n$ divides a place $p_n\in S$ and is not equal to any of the places $p_k$ for $k<n$, and the lemma now follows immediately.
\end{proof}

As we shall find momentarily, our proof of Theorem \ref{InfiniteInvariant} constructs a measure on $\mathcal R$ out of the individual measures that arise from Lemma \ref{NestedFields}. 

\begin{proof}[Proof of Theorem \ref{InfiniteInvariant}]
	Since there are only countably many number fields contained in $E$, we may assume that $F = F_1, F_2, F_3,\ldots $ is a sequence of number fields 
	satisfying the following:
	\begin{itemize}
		\item $E  = \cup_{n=1}^\infty F_n$.
		\item $F_1 \subsetneq F_2 \subsetneq F_2 \subsetneq \cdots$.
		\item If $K\subseteq E$ is a number field then there exists $n\in \nat$ such that $K\subseteq F_n$.
	\end{itemize}
	Now we may assume that $\{p_n:n\in \nat\}\subseteq M_F$ and $\{\mu_n: n\in \nat\}\subseteq \mathcal R^*$ satisfy the conclusion of Lemma \ref{NestedFields}.
	Each element $A\in \mathcal R$ is compact, we have that $A\cap Y(F,p_n) = \emptyset$ for all but finitely many values of $n$.  Therefore, we may define $\mu:\mathcal R\to \real$ by
	\begin{equation} \label{GeneralMu}
		\mu(A) = \sum_{n=1}^\infty \mu_n(A)
	\end{equation}
	and claim that $\mu \in \mathcal R^*$.  In view of our above observations, the right hand side of \eqref{GeneralMu} is a finite sum for any $A\in \mathcal R$.
	We now easily obtain that $\mu$ is a measure on $\mathcal R^*$ with $\supp(\mu) \subseteq X$.
	
	Now suppose $\sigma\in \gal(\alg/E)$ and $A\in \mathcal R^*$.  By the way we have chosen $\mu_n$ with Lemma \ref{NestedFields}, $\mu_n$ is $F_{n+1}$-Galois-Invariant for all $n$.
	Then since $F_{n+1} \subseteq E$, we have $\gal(\alg/E) \subseteq \gal(\alg/F_{n+1})$ and
	\begin{equation*}
		\mu(\sigma(A)) = \sum_{n=1}^\infty \mu_n(\sigma(A)) = \sum_{n=1}^\infty \mu_n(A) = \mu(A),
	\end{equation*}
	showing that $\mu$ is $E$-Galois-Invariant.
	
	Assume now that $K$ is a number field with $K\subseteq E$.  By our assumptions, there must exist $n\in \nat$ such that $K\subseteq F_n$.  We know that $\mu_n$ is not $F_n$-Galois-Invariant
	so there exists $\sigma\in \gal(\alg/F_n)$ and $A\in \mathcal R^*$ such that 
	\begin{equation*}
		\mu_n(A) \ne \mu_n(\sigma(A)).
	\end{equation*}
	Since $\supp(\mu_n) \subseteq Y(F,p_n)$, we may assume without loss of generality, that $A\subseteq Y(F,p_n)$.  This means $\mu_k(A) = \mu_k(\sigma(A)) = 0$ for all $k\ne n$.
	Now we have 
	\begin{equation*}
		\mu(A) = \mu_n(A)  \quad\text{and}\quad \mu(\sigma(A)) = \mu_n(\sigma(A)),
	\end{equation*}
	and since $\sigma\in \gal(\alg/F_n)\subseteq \gal(\alg/K)$, we conclude that $\mu$ cannot be $K$-Galois-Invariant.
\end{proof}

\section{Connection to Consistent Maps} \label{Consistent}

The goal of this section is to translate our results about Galois invariance of measures into results about consistent maps, an object used extensively in \cite{SamuelsClassification,SamuelsConsistent,SamuelsRep}.
We say that a map $c:\mathcal J\to \real$ is {\it consistent} if 
\begin{equation*}
	c(K,v) = \sum_{w\mid v} c(L,w)
\end{equation*}
for all number fields $K$, all places $v$ of $K$, and all finite extensions $L/K$.  The collection $\mathcal J^*$ clearly forms a vector space over $\real$ with addition and scalar
multiplication given by
\begin{equation*}
	(c_1+c_2)(K,v) = c_1(K,v) + c_2(K,v)\quad\text{and}\quad (rc)(K,v) = rc(K,v).
\end{equation*}  
The articles \cite{SamuelsClassification,SamuelsConsistent,SamuelsRep} make heavy use of consistent maps to provide representation theorems 
for various function spaces.  However, according to the author's later work \cite[Theorem 2.3]{SamuelsMeasures}, the map $Y^*:\mathcal R^*\to\mathcal J^*$ given by
\begin{equation*}
	\left[Y^*(\mu)\right](K,v) = \mu(Y(K,v))
\end{equation*}
is an $\real$-vector space isomorphism.  Therefore, it is typical to be able to restate theorems about consistent maps or measures on $\mathcal R^*$ in the language of the other object.

For readers expecting to see the connection between our work and \cite{SamuelsClassification,SamuelsConsistent,SamuelsRep}, we find it useful to define the canonical right Galois action on
consistent maps and to prove that $Y^*(\mu) \sigma = Y^*(\mu\sigma)$.  In this way, we conclude that $\mu$ is $F$-Galois-Invariant if and only if $Y^*(\mu)$ is $F$-Galois-Invariant.
Then Theorems \ref{MainCorrespondence}, \ref{GaloisIsomorphism} and \ref{InfiniteInvariant} can be rephrased in the language of consistent maps.

If $K$ is any algebraic extension of $\rat$ and $\sigma\in G$, then $K/\rat$ is a Galois extension if and only if $\sigma(K) = K$ for all $\sigma\in G$.  
If $\{\alpha_1,\alpha_2,\ldots,\alpha_n\}$ is a basis for $K$ over $\rat$, then $\{\sigma(\alpha_1),\sigma(\alpha_2),\ldots,\sigma(\alpha_n)\}$ 
is a basis for $\sigma(K)$ over $\rat$.  In particular, $K/\rat$ is finite if and only if $\sigma(K)/\rat$ is finite, and in this case $[K:\rat] = [\sigma(K):\rat]$.  We now observe the following lemma 
which relates absolute values on $K$ to absolute values on $\sigma(K)$.  Although its proof is a straightforward exercise, we include it for the sake of completeness.

\begin{lem} \label{AbsValEquivalences}
	Suppose $p$ is a place of $\rat$ and $K$ is any field such that $\rat \subseteq K \subseteq \alg$.  For each $\sigma\in G$, the following properties hold:
	\begin{enumerate}[label=(\roman*)]
		\item\label{ShiftedAbs} If $|\cdot |$ is an absolute value on $K$ dividing $p$ then 
			\begin{equation*}
				\beta\mapsto |\sigma^{-1}(\beta)|
			\end{equation*}
			defines an absolute value on $\sigma(K)$ dividing $p$.
		\item\label{AllAbs} If $\|\cdot\|$ is an absolute value on $\sigma(K)$ then there exists a unique absolute value $|\cdot |$ on $K$ such that 
			\begin{equation*}
				\|\beta\| = |\sigma^{-1}(\beta)| \quad\mbox{for all } \beta\in \sigma(K).
			\end{equation*}
			In this case, $\|\cdot\|$ and $|\cdot |$ extend the same absolute value on $\rat$.
		\item\label{EquivAbs} Suppose $|\cdot |_1, |\cdot |_2$ are absolute values on $K$ and $\|\cdot\|_1,\|\cdot\|_2$ are absolute values on $\sigma(K)$ for which
			\begin{equation*}
				\|\beta\|_1 = |\sigma^{-1}(\beta)|_1\quad\mbox{and}\quad \|\beta\|_2 = |\sigma^{-1}(\beta)|_2
			\end{equation*}
			for all $\beta\in \sigma(K)$.  Then $|\cdot |_1\sim |\cdot |_2$ if and only if $\|\cdot \|_1\sim \|\cdot \|_2$.
	\end{enumerate}
\end{lem}
\begin{proof}
	To establish \ref{ShiftedAbs}, we observe clearly that $|\sigma^{-1}(0)| = 0$.  If $|\sigma^{-1}(\alpha)| = 0$, then since $|\cdot|$ is already assumed to be an absolute value on $K$, 
	we have $\sigma^{-1}(\alpha) = 0$.  It now follows that $\alpha = 0$.  The remaining two absolute value axioms follow from the fact that $|\cdot|$ is an absolute value on $K$ and $\sigma^{-1}$ is 
	an automorphism.  Now assume that $|\cdot |$ divides the place $p$ of $\rat$ and $\alpha\in \rat$.  We clearly have that $\sigma^{-1}$ fixes the elements of $\rat$, and therefore
	\begin{equation*}
		|\sigma^{-1}(\alpha)| = |\alpha|,
	\end{equation*}
	implying that the given map yields an absolute value dividing $p$.
	
	For \ref{AllAbs}, we assume that $\|\cdot\|$ is an absolute value on $\sigma(K)$ and define $|\cdot |$ by
	\begin{equation*}
		|\alpha| = \|\sigma(\alpha)\|\quad \mbox{for all } \alpha\in K.
	\end{equation*}
	By the same argument as in our proof of \ref{ShiftedAbs}, $|\cdot |$ defines an absolute value on $K$.  Moreover, if $\beta\in \sigma(K)$ then 
	\begin{equation*}
		\|\beta\| = \|\sigma(\sigma^{-1}(\beta))\| = |\sigma^{-1}(\beta)|,
	\end{equation*}
	establishing the required equality.  To establish the uniqueness property, we assume $|\cdot|'$ is an absolute value on $K$ such that $\|\beta\| = |\sigma^{-1}(\beta)|'$ for all $\beta\in \sigma(K)$.  
	Then if $\alpha\in K$, we have 
	\begin{equation*}
		|\alpha|' = |\sigma^{-1}(\sigma(\alpha))|' = \|\sigma(\alpha)\| = |\sigma^{-1}(\sigma(\alpha))| = |\alpha|
	\end{equation*}
	completing the proof of \ref{AllAbs}.
	
	Finally for \ref{EquivAbs}, we assume that $|\cdot |_1\sim |\cdot |_2$ so there exists $\theta > 0$ such that $|\alpha|_1 = |\alpha|_2^\theta$ for all $\alpha\in K$.  Now if $\beta\in \sigma(K)$, we obtain
	\begin{equation*}
		\|\beta\|_1 = |\sigma^{-1}(\beta)|_1 = |\sigma^{-1}(\beta)|_2^\theta = \|\beta\|_2^\theta
	\end{equation*}
	as required.  The reverse direction has a similar proof.
\end{proof}

Given a place $v$ of $K$, we let $|\cdot |_v$ be an absolute value from $v$, and we define the absolute value $|\cdot |_{\sigma(v)}$ on $\sigma(K)$ according to the formula
\begin{equation} \label{PlaceAction}
	|\alpha|_{\sigma(v)} = |\sigma^{-1}(\alpha)|_v.
\end{equation}
Thanks to Lemma \ref{AbsValEquivalences}, $\sigma(v)$ defines a unique place of $\sigma(K)$ which is independent of the particular absolute value $|\cdot |_v$ from $v$.  
Since $\sigma^{-1}$ fixes the elements of $\rat$, $\sigma(v)$ and $v$ must divide the same place of $\rat$. The next proposition shows that \eqref{PlaceAction} yields a left action of $G$ on $\mathcal J$.

\begin{prop} \label{BaseAction}
	For each number field $K$ and each place $v$ of $K$, we let $\sigma(v)$ be defined according to \eqref{PlaceAction}.  Then the following conditions hold:
	\begin{enumerate}[label=(\roman*)]
		\item\label{BaseActionAction} The map $(\sigma,(K,v)) \mapsto (\sigma(K),\sigma(v))$ defines a left group action of $G$ on $\mathcal J$.  
		\item\label{ActionCommute} If $\sigma\in G$ and $(K,v)\in \mathcal J$ then $\sigma(Y(K,v)) = Y(\sigma(K),\sigma(v)).$
	\end{enumerate}
\end{prop}
\begin{proof}
	We begin with our proof of \ref{BaseActionAction}.
	If $1$ denotes the identity element of $G$ then obviously $(1(K),1(v)) = (K,v)$ for all $(K,v)\in \mathcal J$.  Now we assume that $(K,v)\in \mathcal J$ and $\sigma,\tau\in G$.
	By definition we have that $\sigma(\tau(K)) = (\sigma\tau)(K)$.  Suppose $|\cdot|_v$ is an absolute value on $K$ from the place $v$ and $\gamma\in \sigma(\tau(K))$.  
	Then by \eqref{PlaceAction}, we have that
	\begin{align*}
		|\gamma|_{(\sigma\tau)(v)} & = |(\sigma\tau)^{-1}(\gamma)|_v \\
							& = |\tau^{-1}(\sigma^{-1}(\gamma))|_v \\
							& = |\sigma^{-1}(\gamma)|_{\tau(v)} \\
							& = |\gamma|_{\sigma(\tau(v))},
	\end{align*}
	proving that $(\sigma\tau)(v)$ and $\sigma(\tau(v))$ are equal as places of $\sigma(\tau(K))$.  We have now established that $$((\sigma\tau)(K),(\sigma\tau)(v)) = (\sigma(\tau(K)),\sigma(\tau(v)))$$ 
	as is required.	
	
	Proceeding with \ref{ActionCommute}, we begin by assuming that $x\in \sigma(Y(K,v))$ so there exists $y\in Y(K,v)$ such that $x = \sigma(y)$.  We know that $x$ is a place of $\alg$ 
	so we must now prove that $x$ divides $\sigma(v)$.  To see this, assume that $|\cdot |_x$ is an absolute value on $\alg$ from the place $x$.  For each $\beta\in \sigma(K)$, we have
	\begin{equation*}
		|\beta|_x = |\beta|_{\sigma(y)} = |\sigma^{-1}(\beta)|_y,
	\end{equation*}
	where the second equality follows from \eqref{PlaceAction}. By definition, we know that $y\mid v$ and $\sigma^{-1}(\beta)\in K$ so that
	\begin{equation*}
		|\beta|_x = |\sigma^{-1}(\beta)|_v = |\beta|_{\sigma(v)}
	\end{equation*}
	showing that $x$ must divide $\sigma(v)$.  
	
	Now assume that $x\in Y(\sigma(K),\sigma(v))$ so that $x$ is a place of $\alg$ dividing $\sigma(v)$.  We must prove that $\sigma^{-1}(x) \in Y(K,v)$.  For each $\alpha\in K$, definition \eqref{PlaceAction}
	yields that $|\alpha|_{\sigma^{-1}(x)} = |\sigma(\alpha)|_x$.  Letting $|\cdot |_{\sigma(v)}$ be the restriction of $|\cdot |_x$ to $\sigma(K)$, we obtain
	\begin{equation*}
		|\alpha|_{\sigma^{-1}(x)} = |\sigma(\alpha)|_{\sigma(v)} = |\alpha|_v
	\end{equation*}
	showing that $\sigma^{-1}(x)$ divides $v$, as required.
\end{proof}

For simplicity, we shall write $\sigma(K,v) = (\sigma(K),\sigma(v))$ for the action described in Proposition \ref{BaseAction}\ref{BaseActionAction} and interpret $Y$ as a map $Y:\mathcal J\to \mathcal R$.
In this notation, Proposition \ref{BaseAction}\ref{ActionCommute} shows that $\sigma\circ Y = Y\circ\sigma$ for all $\sigma\in G$.  Because of this left action of $G$ on $\mathcal J$, we obtain that
\begin{equation} \label{RightActionDef}
	c\sigma:\mathcal J\to \real,\quad (c\sigma)(K,v) = c(\sigma(K),\sigma(v))
\end{equation}
is a well-defined map.

\begin{prop} \label{DualAction}
	For each consistent map $c$, we let $c\sigma$ be defined as in \eqref{RightActionDef}. Then the following conditions hold:
	\begin{enumerate}[label=(\roman*)]
		\item The map $(c,\sigma)\mapsto c\sigma$ defines a right group action of $G$ on $\mathcal J^*$.
		\item $Y^*(\mu\sigma) = Y^*(\mu)\sigma$ for all $\mu\in \mathcal R^*$ and all $\sigma \in G$.
	\end{enumerate}
\end{prop}
\begin{proof}
	If $c:\mathcal J\to \real$ is a consistent map and $\sigma\in G$, we must first prove that $c\sigma$ is also consistent.  
	Let $(K,v) \in \mathcal J$ and let $L/K$ be a finite extension.  We need to show that
	\begin{equation} \label{SigmaConsistent}
		c(\sigma(K),\sigma(v)) = \sum_{w\mid v} c(\sigma(L),\sigma(w)).
	\end{equation}
	Clearly $\sigma(L)$ is a finite extension of $\sigma(K)$ and $\sigma(K)$ is a finite extension of $\rat$.  
	Now let $|\cdot |_v$ be an absolute value on $K$ from the place $v$, and for each place $w$ of $L$ dividing $v$, let $|\cdot |_w$ be an absolute value
	from $w$ that extends $|\cdot |_v$.  For each $\alpha\in \sigma(K)$, we have that
	\begin{equation*}
		|\alpha|_{\sigma(w)} = |\sigma^{-1}(\alpha)|_w = |\sigma^{-1}(\alpha)|_v = |\alpha|_{\sigma(v)},
	\end{equation*}
	which shows that $\sigma(w)$ is a place of $\sigma(L)$ dividing $\sigma(v)$.
	
	Now let $W_v(L/K)$ be the set of places of $L$ that divide $v$.  Our above observations ensure that $\sigma:W_v(L/K)\to W_{\sigma(v)}(\sigma(L)/\sigma(K))$ is a well-defined map.  However, if 
	$x\in W_{\sigma(v)}(\sigma(L)/\sigma(K))$ then clearly $\sigma^{-1}(x)\in W_v(L/K)$ and $\sigma(\sigma^{-1}(x)) = x$, showing that $\sigma$ is surjective.  Moreover, if $\sigma(w_1) = \sigma(w_2)$ then
	\begin{equation*}
		|\alpha|_{\sigma(w_1)} = |\alpha|_{\sigma(w_2)} \quad\mbox{for all } \alpha\in \sigma(L).
	\end{equation*}
	By the definition \eqref{PlaceAction}, we obtain that
	\begin{equation*}
		|\sigma^{-1}(\alpha)|_{w_1} = |\sigma^{-1}(\alpha)|_{w_2}\quad\mbox{for all } \alpha\in \sigma(L).
	\end{equation*}
	From the fact that $\sigma$ is a bijection from $L$ to $\sigma(L)$, we conclude that $w_1 = w_2$.  We have now shown that $\sigma:W_v(L/K)\to W_{\sigma(v)}(\sigma(L)/\sigma(K))$ is a bijection.
	Finally, we obtain
	\begin{equation*}
		\sum_{w\mid v} c(\sigma(L),\sigma(w)) =  \sum_{w\mid \sigma(v)} c(\sigma(L),w) = c(\sigma(K),\sigma(v)),
	\end{equation*}
	where the last equality follows from the fact that $c$ is consistent.  Now the remaining properties of a right group action follow easily.
	
	From Proposition \ref{BaseAction}\ref{ActionCommute}, we know that $Y\circ\sigma = \sigma\circ Y$.  Therefore, if $\mu\in \mathcal R^*$, we have
	\begin{equation*}
		Y^*(\mu\sigma) = \mu\sigma\circ Y = \mu\circ\sigma\circ Y = \mu\circ Y \circ \sigma = Y^*(\mu)\circ \sigma,
	\end{equation*}
	which establishes the second statement of the proposition.
\end{proof}

Proposition \ref{DualAction} implies that $\mu$ is $F$-Galois-Invariant if and only if $Y^*(\mu)$ is $F$-Galois-Invariant.  
Since $Y^*$ is known to be an isomorphism, we may now restate our main results in the language of consistent maps.  
For instance, we obtain a new version of Theorem \ref{MainCorrespondence}.

\begin{thm}[Restatement of Theorem \ref{MainCorrespondence}] \label{NewCorr}
	Suppose that $c\in \mathcal J^*$ and $F$ is a number field.  Then $c$ is $F$-Galois-Invariant if and only if 
	\begin{equation} \label{GaloisInvarianceEq}
		c(K,v) = \frac{[K_v:F_p]}{[K:F]} c(F,p)
	\end{equation}
	for all places $p$ of $F$, all finite extensions $K/F$, and all places $v$ of $K$ dividing $p$.
\end{thm}

The reader might notice a strong similarity between Theorem \ref{NewCorr} and the author's 2022 result \cite[Lemma 4.1]{SamuelsClassification}.  
That earlier result appears to assert exactly the same claim as Theorem \ref{NewCorr} regarding those consistent maps described in \cite{SamuelsClassification}.  
However, the consistent maps of \cite{SamuelsClassification} are defined only over non-Archimedean places of $\rat$,
and according to \cite[Theorem 1.1]{SamuelsClassification}, such maps are in one-to-one correspondence with the algebraic dual $\mathcal V^*$ of $\mathcal V := \algt/\overline{\mathbb Z}^\times.$
The Galois action described in \cite{SamuelsClassification} arises not from \eqref{MuAction} or from Proposition \ref{DualAction}, but rather, from a corresponding action on $\mathcal V^*$.  As a result, 
Theorem \ref{NewCorr} describes a different Galois action from any prior results, and in particular, our proof cannot rely on \cite[Lemma 4.1]{SamuelsClassification}.

Of course, Theorem \ref{GaloisIsomorphism} can be restated in a similar manner by applying the definition of $Y^*$ along with Proposition \ref{DualAction}.
We let $\mathcal I_F^*$ denote the vector space of $F$-Galois-Invariant consistent maps and conclude our paper with this assertion.

\begin{thm}[Restatement of Theorem \ref{GaloisIsomorphism}]
	The map $c\mapsto (c(F,p))_{p\in M_F}$ defines an $\real$-vector space isomorphism from $\mathcal I_F^*$ to $\real^F$.
\end{thm}

\bibliographystyle{abbrv}
\bibliography{HaarLikeMeasure}

@article {AllcockVaaler,
    AUTHOR = {Allcock, Daniel and Vaaler, Jeffrey D.},
     TITLE = {A {B}anach space determined by the {W}eil height},
   JOURNAL = {Acta Arith.},
  FJOURNAL = {Acta Arithmetica},
    VOLUME = {136},
      YEAR = {2009},
    NUMBER = {3},
     PAGES = {279--298},
      ISSN = {0065-1036},
   MRCLASS = {11J25 (11G50 11R04 46B04)},
  MRNUMBER = {2475695},
MRREVIEWER = {Roland Qu\^{e}me},
       DOI = {10.4064/aa136-3-6},
       URL = {https://doi.org/10.4064/aa136-3-6},
}

@article {SamuelsClassification,
    AUTHOR = {Samuels, Charles L.},
     TITLE = {A classification of {$\mathbb Q$}-valued linear functionals on
              {$\overline {\mathbb Q}^{\times }$} modulo units},
   JOURNAL = {Acta Arith.},
  FJOURNAL = {Acta Arithmetica},
    VOLUME = {205},
      YEAR = {2022},
    NUMBER = {4},
     PAGES = {341--370},
      ISSN = {0065-1036},
   MRCLASS = {11R04 (11A25 11G50 11R32 46E10 46E15)},
  MRNUMBER = {4504436},
MRREVIEWER = {W. Narkiewicz},
       DOI = {10.4064/aa211123-30-8},
       URL = {https://doi.org/10.4064/aa211123-30-8},
}

@article {SamuelsConsistent,
    AUTHOR = {Samuels, Charles L.},
     TITLE = {Consistent maps and their associated dual representation
              theorems},
   JOURNAL = {Colloq. Math.},
  FJOURNAL = {Colloquium Mathematicum},
    VOLUME = {178},
      YEAR = {{\noopsort{a}}2025},
    NUMBER = {1},
     PAGES = {11--30},
      ISSN = {0010-1354,1730-6302},
   MRCLASS = {46B10 (08C20 11G50 11R04 46B25)},
  MRNUMBER = {4907919},
       DOI = {10.4064/cm9180-3-2025},
       URL = {https://doi.org/10.4064/cm9180-3-2025},
}

@article{SamuelsRep, 
  author  = {Samuels, Charles L.},
  title   = {A classification of {$\mathbb{Q}$}-linear maps from {$\overline{\mathbb{Q}}^\times/\overline{\mathbb{Q}}^\times_{\mathrm{tors}}$} to {$\mathbb{R}$}}, 
  doi     = {10.4153/S0008439525101343}, 
  journal = {Canad. Math. Bull.}, 
  year    = {{\noopsort{b}}2025}, 
  pages   = {1--19}
}

@article{SamuelsMeasures,
    AUTHOR = {Samuels, Charles L.},
     TITLE = {The correspondence between consistent maps and measures on the places of {$\overline{\mathbb Q}$}},
     journal={New Zealand J. Math.},
   FJOURNAL = {New Zealand Journal of Mathematics},
   YEAR = {to appear},
      URL = {https://drive.google.com/file/d/16RKMhPi1f8-LC8WMHwlN2yCd9DvA0w0X/view},
}

@article {FiliMinerDirichlet,
    AUTHOR = {Fili, Paul and Miner, Zachary},
     TITLE = {A generalization of {D}irichlet's unit theorem},
   JOURNAL = {Acta Arith.},
  FJOURNAL = {Acta Arithmetica},
    VOLUME = {162},
      YEAR = {2014},
    NUMBER = {4},
     PAGES = {355--368},
      ISSN = {0065-1036},
   MRCLASS = {11R27 (11R04)},
  MRNUMBER = {3181146},
MRREVIEWER = {Cornelius Greither},
       DOI = {10.4064/aa162-4-3},
       URL = {https://doi.org/10.4064/aa162-4-3},
}

@book {Milne,
    AUTHOR = {Milne, J. S.},
     TITLE = {Fields and {G}alois theory},
 PUBLISHER = {Kea Books, Ann Arbor, MI},
      YEAR = {[2022] \copyright 2022},
     PAGES = {viii+189},
      ISBN = {979-8-218-07399-2},
   MRCLASS = {12-01 (11-01 11R32)},
  MRNUMBER = {4506896},
MRREVIEWER = {Martin\ Epkenhans},
}

@book{Neukirch,
    AUTHOR = {Neukirch, J\"{u}rgen},
     TITLE = {Algebraic number theory},
    SERIES = {Grundlehren der mathematischen Wissenschaften [Fundamental
              Principles of Mathematical Sciences]},
    VOLUME = {322},
      NOTE = {Translated from the 1992 German original and with a note by
              Norbert Schappacher,
              With a foreword by G. Harder},
 PUBLISHER = {Springer-Verlag, Berlin},
      YEAR = {1999},
     PAGES = {xviii+571},
      ISBN = {3-540-65399-6},
   MRCLASS = {11Rxx (11-02 11S15 11S31 14C40)},
  MRNUMBER = {1697859},
MRREVIEWER = {Cornelius\ Greither},
       DOI = {10.1007/978-3-662-03983-0},
       URL = {https://doi.org/10.1007/978-3-662-03983-0},
}

@article {AbergSamuels,
    AUTHOR = {Aberg, L. and Samuels, C. L.},
     TITLE = {The connections between consistent maps and measures},
   JOURNAL = {PUMP J. Undergrad. Res.},
  FJOURNAL = {The PUMP Journal of Undergraduate Research},
    VOLUME = {7},
      YEAR = {2024},
     PAGES = {69--78},
      ISSN = {2765-8724,2576-3725},
   MRCLASS = {11R04 (11G50 46S10)},
  MRNUMBER = {4707868},
       DOI = {10.46787/pump.v7i0.4030},
       URL = {https://doi.org/10.46787/pump.v7i0.4030},
}

@book{Kesavan,
    AUTHOR = {Kesavan, S.},
     TITLE = {Measure and integration},
    SERIES = {Texts and Readings in Mathematics},
    VOLUME = {77},
 PUBLISHER = {Hindustan Book Agency, New Delhi},
      YEAR = {[2019] \copyright 2019},
     PAGES = {xii+238},
      ISBN = {978-93-86279-77-4},
   MRCLASS = {28-01},
  MRNUMBER = {4316247},
}

@book {Cohn,
    AUTHOR = {Cohn, Donald L.},
     TITLE = {Measure theory},
    SERIES = {Birkh\"auser Advanced Texts: Basler Lehrb\"ucher.
              [Birkh\"auser Advanced Texts: Basel Textbooks]},
   EDITION = {Second},
 PUBLISHER = {Birkh\"auser/Springer, New York},
      YEAR = {2013},
     PAGES = {xxi+457},
      ISBN = {978-1-4614-6955-1; 978-1-4614-6956-8},
   MRCLASS = {28-01},
  MRNUMBER = {3098996},
MRREVIEWER = {Ville\ Suomala},
       DOI = {10.1007/978-1-4614-6956-8},
       URL = {https://doi.org/10.1007/978-1-4614-6956-8},
}

@book {Kallenberg,
    AUTHOR = {Kallenberg, Olav},
     TITLE = {Foundations of modern probability},
    SERIES = {Probability Theory and Stochastic Modelling},
    VOLUME = {99},
   EDITION = {Third},
 PUBLISHER = {Springer, Cham},
      YEAR = {[2021] \copyright 2021},
     PAGES = {xii+946},
      ISBN = {978-3-030-61871-1; 978-3-030-61870-4},
   MRCLASS = {60-01 (60A10 60G05)},
  MRNUMBER = {4226142},
MRREVIEWER = {Myron\ Hlynka},
       DOI = {10.1007/978-3-030-61871-1},
       URL = {https://doi.org/10.1007/978-3-030-61871-1},
}

@incollection {Gubler,
    AUTHOR = {Gubler, Walter},
     TITLE = {Heights of subvarieties over {$M$}-fields},
 BOOKTITLE = {Arithmetic geometry ({C}ortona, 1994)},
    SERIES = {Sympos. Math.},
    VOLUME = {XXXVII},
     PAGES = {190--227},
 PUBLISHER = {Cambridge Univ. Press, Cambridge},
      YEAR = {1997},
      ISBN = {0-521-59133-3},
   MRCLASS = {14G40 (14G25 32H30)},
  MRNUMBER = {1472498},
MRREVIEWER = {J\"org\ Jahnel},
}

@book {ChenMoriwaki,
    AUTHOR = {Chen, Huayi and Moriwaki, Atsushi},
     TITLE = {Arakelov geometry over adelic curves},
    SERIES = {Lecture Notes in Mathematics},
    VOLUME = {2258},
 PUBLISHER = {Springer, Singapore},
      YEAR = {[2020] \copyright 2020},
     PAGES = {xviii+450},
      ISBN = {978-981-15-1727-3; 978-981-15-1728-0},
   MRCLASS = {14G40 (11G35 11G50 37P30)},
  MRNUMBER = {4292529},
MRREVIEWER = {Shu\ Kawaguchi},
       DOI = {10.1007/978-981-15-1728-0},
       URL = {https://doi.org/10.1007/978-981-15-1728-0},
}

@book {DeitmarEchterhoff,
    AUTHOR = {Deitmar, Anton and Echterhoff, Siegfried},
     TITLE = {Principles of harmonic analysis},
    SERIES = {Universitext},
   EDITION = {Second},
 PUBLISHER = {Springer, Cham},
      YEAR = {2014},
     PAGES = {xiv+332},
      ISBN = {978-3-319-05791-0; 978-3-319-05792-7},
   MRCLASS = {43-01 (22E30 46J10 46L05)},
  MRNUMBER = {3289059},
       DOI = {10.1007/978-3-319-05792-7},
       URL = {https://doi.org/10.1007/978-3-319-05792-7},
}

\end{document}